\documentclass[11pt,a4paper,reqno]{amsart}
\usepackage[T1]{fontenc}
\usepackage{newtxtext}
\usepackage{mathtools}
\usepackage{newtxmath}
\usepackage{microtype}
\usepackage[a4paper,textwidth=161mm,textheight=245mm,centering,headsep=8mm]{geometry}
\usepackage{xcolor}
\definecolor{linkink}{RGB}{18,66,100}
\usepackage[colorlinks,linkcolor=linkink,citecolor=linkink,urlcolor=linkink,
pdftitle={The sharp isoperimetric inequality for minimal surfaces in arbitrary codimension},
pdfauthor={Yuxiang Li, Yunqing Wu, Jie Zhou},
pdfdisplaydoctitle=true,bookmarksnumbered=true]{hyperref}
\usepackage{bookmark}
\makeatletter
\renewcommand{\author@andify}{\nxandlist{\unskip, }{\unskip, }{\unskip, }}
\makeatother

\newtheorem{theorem}{Theorem}[section]
\newtheorem{proposition}[theorem]{Proposition}
\newtheorem{lemma}[theorem]{Lemma}
\numberwithin{equation}{section}
\newcommand{\R}{\mathbb R}
\newcommand{\E}{\mathbb E}
\newcommand{\HH}{\mathbf H}
\newcommand{\dd}{\,\mathrm d}
\newcommand{\dmu}{\,\mathrm d\mu}
\newcommand{\ds}{\,\mathrm ds}
\newcommand{\dl}{\,\mathrm d\lambda}
\newcommand{\tr}{\operatorname{tr}}
\newcommand{\op}{\mathrm{op}}
\newcommand{\trans}{\mathsf T}
\newcommand{\normn}[1]{\left\|#1\right\|_*}

\newcommand{\length}{\operatorname{length}}
\newcommand{\Id}{\mathrm I}
\newcommand{\Ga}{\Gamma}
\newcommand{\Sec}[1]{Section~\ref{#1}}
\newcommand{\proofstep}[2]{%
	\noindent\textbf{Step~#1.}\enspace\textit{#2.}\enspace\ignorespaces}
\title[Isoperimetry for minimal surfaces in arbitrary codimension]
{The sharp isoperimetric inequality\\ for minimal surfaces in arbitrary codimension}
\author[Y. Li]{Yuxiang Li}
\address{Department of Mathematical Sciences, Tsinghua University,
	Beijing, People's Republic of China}
\email{liyuxiang@tsinghua.edu.cn}
\author[Y. Wu]{Yunqing Wu}
\address{The Institute of Geometry and Physics,
	University of Science and Technology of China, Hefei, Anhui, People's Republic of China}
\email{yqwu19@ustc.edu.cn}
\author[J. Zhou]{Jie Zhou}
\address{School of Mathematical Sciences, Capital Normal University,
	Beijing, People's Republic of China}
\email{zhoujiemath@cnu.edu.cn}
\date{}

\begin{document}
	\begin{abstract}
		We prove the sharp isoperimetric inequality $4\pi A\le L^2$ for compact
		immersed minimal surfaces in $\R^n$ for every $n\ge 2$.
		Equality characterizes embedded
		round planar disks. We also obtain corresponding sharp Sobolev inequalities.
	\end{abstract}
	\maketitle
	
	\section{Introduction}\label{sec:intro}
	
	Among bounded planar domains of a given perimeter, the round disk has the
	largest area. Does the same bound hold for a minimal surface spanning
	several closed curves in $\R^n$? The curves need not be coplanar,
	and the surface need not minimize area. We answer this question
	in every ambient dimension.
	
	\begin{theorem}\label{thm:min}
		For a smooth minimal immersion $X\colon\Sigma^2\to\R^n$ of a nonempty
		compact surface with smooth boundary, the area $A$ and boundary length
		$L$ in the induced metric satisfy
		\begin{equation}\label{eq:iso}
			4\pi A\le L^2 .
		\end{equation}
		Equality holds if and only if $X$ embeds $\Sigma$ as a round disk in an
		affine two-plane.
	\end{theorem}
	
	Throughout, $n\ge2$. We allow disconnected and nonorientable surfaces.
	We write $\Ga=\partial\Sigma$ and denote the induced area measure by
	$\mu$ and the boundary arclength element by $\mathrm ds$.
	For general immersions, we write $\HH=\Delta_\Sigma X$ for the trace
	of the second fundamental form and allow $\Ga$ to be empty.
	
	\begin{theorem}\label{thm:main}
		Every smooth immersion $X\colon\Sigma^2\to\R^n$ of a nonempty compact
		surface with smooth boundary satisfies
		\begin{equation}\label{eq:main}
			2\sqrt{\pi A}\le L+\int_\Sigma |\HH|\dmu .
		\end{equation}
		Equality holds precisely for an embedded round planar disk.
	\end{theorem}
	
	The same constant occurs in two Sobolev inequalities.
	
	\begin{theorem}\label{thm:sob}
		Under the hypotheses of Theorem~\ref{thm:main}, every nonnegative
		$f\in C^\infty(\Sigma)$ satisfies
		\begin{equation}\label{eq:weak}
			2\sqrt{\pi}\,\|f\|_{L^2(\Sigma)}
			\le\int_\Sigma\big(|\nabla_\Sigma f|+f|\HH|\big)\dmu
			+\int_\Ga f\ds .
		\end{equation}
		If $\Sigma$ is orientable, then
		\begin{equation}\label{eq:strong}
			2\sqrt{\pi}\,\|f\|_{L^2(\Sigma)}
			\le\int_\Sigma\sqrt{|\nabla_\Sigma f|^2+f^2|\HH|^2}\dmu
			+\int_\Ga f\ds .
		\end{equation}
		In either inequality a nonzero function attains equality precisely
		when it is a positive constant on one connected component embedded
		as a round planar disk and vanishes on every other component.
	\end{theorem}
	
	Positive constants on a round disk show that $2\sqrt\pi$ is sharp
	in both inequalities. When $\HH=0$, the two estimates coincide,
	so the sharp Sobolev inequality holds on minimal surfaces without
	an orientability assumption.
	
	\subsection*{Previous results}
	Carleman~\cite{Carleman} proved the disk case in $\R^3$.
	Li, Schoen, and Yau~\cite[Theorem~1]{LSY} proved~\eqref{eq:iso} for
	weakly connected boundaries in $\R^n$. Choe~\cite[Theorem~2 and Corollary~2]{Choe90}
	treated boundaries that are radially connected from a point of the
	surface, including the case of two boundary components. He later
	proved the inequality for one or two boundary components in
	Cartan--Hadamard manifolds~\cite[Theorem~1 and the remark on p.~212]{Choe99}.
	The unrestricted Euclidean question appears as Open Problem~1.1 in
	Choe's survey~\cite[p.~327]{Choe}. Fan and Kwong~\cite[Theorem~3.7]{FK}
	refined the inequality for connected embedded surfaces with weakly
	connected boundary. Their estimate for embedded surfaces with arbitrarily
	many boundary components includes a term involving the component
	centroids~\cite[Theorem~3.8]{FK}.
	
	The classical Sobolev inequalities of Allard~\cite[\S7]{Allard} and
	Michael and Simon~\cite{MS} imply isoperimetric bounds with nonsharp
	constants. In every intrinsic dimension at least two,
	Brendle~\cite[Corollary~2 and Theorem~3]{Brendle} proved the sharp
	Sobolev inequality for positive smooth functions in codimension two
	and characterized equality. The codimension-one case follows by
	adding a flat normal direction. Brendle and Eichmair~\cite[Corollary~2]{BE}
	gave an optimal transport proof for $f\equiv1$.
	In a recent preprint, Han and Xu~\cite[Corollary~4.2]{HX} obtain
	the sharp inequality with the square-root integrand for positive
	smooth functions in codimensions one through four, without assuming
	orientability. In arbitrary codimension our proof of~\eqref{eq:strong}
	uses an orientation, whereas~\eqref{eq:weak} holds on every immersed surface
	under the hypotheses of Theorem~\ref{thm:main}.
	
	\subsection*{Simon's argument and the disk}
	Leon Simon's proof of $2\pi A\le L^2$ uses the fields $\frac{z}{|z|^2}$ and
	$\frac{z}{|z|}$ on $\R^n\setminus\{0\}$. Topping~\cite[\S4, pp.~544--545]{Topping}
	presents the argument in Sobolev form. We recall it to locate the loss
	in the constant. Let $\nu$ be the outward unit conormal along $\Ga$.
	Choose an orientation on each boundary component independently and
	let $\tau$ be the corresponding unit tangent. For $x,p\in\Sigma$, we set
	\begin{equation}\label{eq:chord}
		r(x,p)=|X(x)-X(p)|,\qquad
		e(x,p)=\frac{X(x)-X(p)}{r(x,p)}\quad\text{if }r(x,p)>0 .
	\end{equation}
	We set integrands involving $e(x,p)$ or $\frac{1}{r(x,p)}$ to zero
	on $\{(x,p):r(x,p)=0\}$. We justify this convention in \Sec{sec:setup}.
	For a minimal immersion, we pair the conormal integral $J$ arising
	from the first field with a tangential integral $E$ related to the
	secant integral of Banchoff and Pohl~\cite{BP}. We set
	\begin{equation}\label{eq:introJE}
		\begin{aligned}
			J&=\int_\Ga\int_\Sigma
			\frac{-\nu(p)\cdot e(x,p)}{r(x,p)}\dmu(x)\ds(p),\\
			E&=\iint_{\Ga\times\Ga}
			\big(\tau(x)\cdot e(x,p)\big)\big(\tau(p)\cdot e(x,p)\big)\ds(x)\ds(p).
		\end{aligned}
	\end{equation}
	In the embedded case, we can write Simon's argument in the form
	\[
	2\pi A\le J\le
	\int_\Ga\int_\Sigma\frac{1}{r(x,p)}\dmu(x)\ds(p)\le L^2 .
	\]
	Centered at $X(x)$ for an interior point $x$, the first field has
	limiting flux $2\pi$ and nonnegative tangential divergence away from
	the center. The middle inequality replaces $-\nu(p)\cdot e(x,p)$ by $1$.
	For the last inequality, we apply the divergence theorem to the
	second field centered at $X(p)$ for $p\in\Ga$.
	On a round disk, $J=2\pi A$ since the first field has zero tangential
	divergence away from its center. By the chord identity in \Sec{sec:upper},
	we also have $E=\frac{L^2}{2}=2\pi A$ on the disk.
	Motivated by these equalities, we prove for every minimal immersion that
	\begin{equation}\label{eq:bridge}
		4\pi A\le J+E\le L^2 .
	\end{equation}
	
	\subsection*{Why two counts are needed}
	Let $P\colon\R^n\to\R^2$ be a random linear map with the Gaussian law
	defined in \Sec{sec:lower}, and let $\E$ denote expectation over $P$.
	For fixed $P$, let $m_P(y)$ count the preimages of $y$ under $P\circ X$
	and let $\omega_P(y)$ be the total winding number of the projected
	boundary about $y$. We show that
	\[
	\E\int_{\R^2}m_P\dd y=A,\qquad
	2\pi\,\E\int_{\R^2}m_P^2\dd y\le J,\qquad
	2\pi\,\E\int_{\R^2}\omega_P^2\dd y=E .
	\]
	One Gaussian identity for products of planar determinants underlies
	both second moments. For $J$, we apply the first variation formula to
	a regularized logarithmic potential. For $E$, we apply Stokes' theorem
	twice to the same potential on cones over the boundary curves.
	
	The inequality $m_P^2\ge 2m_P$ fails only when $m_P=1$.
	At every regular value off the projected boundary, $m_P$ and $\omega_P$
	agree modulo two. Thus $\omega_P$ is odd when $m_P=1$, and
	$m_P^2+\omega_P^2\ge2m_P$ almost everywhere. Averaging proves the
	lower bound in~\eqref{eq:bridge}.
	
	For the upper bound, we retain the factor $-\nu(p)\cdot e(x,p)$
	by modifying Simon's second field. The divergence theorem then
	bounds $J$ by an integral over $\Ga\times\Ga$, which we estimate
	together with $E$. The two integrands pair with the orthonormal
	vectors $\nu(x)$ and $\tau(x)$. Subtracting a gradient from the
	tangential field preserves its integral along each closed curve.
	For a suitable choice of gradient, a bound on the sum of the two
	singular values yields $J+E\le L^2$.
	
	Ros and Stone obtained $L^2\ge 2\sqrt{2}\pi A$ by refining Simon's
	argument. See Choe~\cite[\S10.2, Theorem~10.3]{Choe} for Ros's proof
	and Stone~\cite[Lemma~4.3]{Stone}.
	The reflected tangent in our construction occurs in H\'elein's
	planar calibration argument~\cite[p.~1214]{Helein}. Choe~\cite[p.~347]{Choe}
	discusses the difficulty of extending that argument to minimal surfaces.
	The corresponding reflection of the conormal occurs in
	Stone~\cite[Lemma~4.1]{Stone} and in McGrath's planar deficit
	formula~\cite{McGrath}.
	
	\subsection*{The Sobolev estimates}
	Applying Theorem~\ref{thm:main} to the superlevel sets of $f$ and
	integrating over the levels yields~\eqref{eq:weak} by the coarea formula
	and the integral triangle inequality in $L^2$.
	For~\eqref{eq:strong}, we weight the surface by $f$ before applying
	the first variation formula. The two interior terms then occur as a
	single vector $\nabla_\Sigma f+f\HH$. An orientation lets us rotate
	its tangential part through $\frac{\pi}{2}$ and apply Stokes' theorem on the
	surface itself. The two weighted integrals combine into a nonnegative
	kernel whose contribution near the diagonal is at least
	$4\pi\int_\Sigma f^2\dmu$.
	
	We incorporate mean curvature in \Sec{sec:setup}, prove the lower bound
	in \Sec{sec:lower} and the upper bound in Sections~\ref{sec:upper}--\ref{sec:matrix},
	and analyze equality in \Sec{sec:rigid}. We prove Theorem~\ref{thm:sob}
	in \Sec{sec:weighted}.
	
	\section{First variation and the two integrals}\label{sec:setup}
	
	We identify tangent vectors with their images under $dX$ and write
	$T_x=dX_x(T_x\Sigma)\subset\R^n$. Let $\Pi_x\colon\R^n\to\R^n$ be
	the orthogonal projection onto $T_x$. For any orthonormal basis
	$v_1,v_2$ of $T_x$,
	\[
	\Pi_x=v_1v_1^{\trans}+v_2v_2^{\trans},\qquad
	\Pi_x u=(u\cdot v_1)v_1+(u\cdot v_2)v_2 .
	\]
	We write $\Id_n$ for the identity on $\R^n$ and
	$D:F=\tr(D^{\trans}F)$ for the matrix inner product.
	For a linear map $D$ on $\R^n$ and a plane $S$ with orthonormal
	basis $(u_i)$, we set $\tr_S D=\sum_i u_i\cdot Du_i$. In particular,
	\[
	\tr_{T_x}D=\sum_{i=1}^2 v_i\cdot Dv_i=D:\Pi_x .
	\]
	
	We extend arclength on $\Ga$ by zero to a measure $\ds_\Ga$ on $\Sigma$. Since $\mu(\Ga)=0$, the measures $\ds_\Ga$ and
	$|\HH|\dmu$ are mutually singular. We set
	\[
	\dd\lambda=\ds_\Ga+|\HH|\dmu,\qquad
	M=\lambda(\Sigma)=L+\int_\Sigma|\HH|\dmu .
	\]
	The outward unit conormal $\nu$ is defined without orienting $\Sigma$.
	We choose a continuous unit tangent $\tau$ on each boundary component
	independently. We define $N$ and $B$ $\lambda$-almost everywhere by
	\begin{equation}\label{eq:frame}
		(N,B)=
		\begin{cases}
			(\nu,\tau) &\text{on }\Ga,\\
			\left(-\frac{\HH}{|\HH|},0\right)&\text{in the interior where }|\HH|>0 .
		\end{cases}
	\end{equation}
	By~\eqref{eq:frame}, we have $|N|=1$, $B\perp N$ and $|B|\le1$
	$\lambda$-almost everywhere. As identities of vector-valued measures
	on $\Sigma$, we obtain
	\[
	N\dl=\nu\ds_\Ga-\HH\dmu,\qquad B\dl=\tau\ds_\Ga .
	\]
	For every $C^1$ ambient vector field $Z$ and every $C^1$ function
	$\phi$ on $\R^n$,
	\begin{align}
		\int_\Sigma \tr_{T_x} DZ(X(x))\dmu(x)
		&=\int_\Sigma Z(X(x))\cdot N(x)\dl(x) ,\label{eq:fv}\\
		\int_\Sigma \nabla\phi(X(x))\cdot B(x)\dl(x)&=0 .\label{eq:closed}
	\end{align}
	The first identity is the divergence formula on the immersion.
	For the second, integrating along the oriented boundary circles, we obtain
	\[
	\int_\Sigma \nabla\phi(X(x))\cdot B(x)\dl(x)
	=\int_\Ga \frac{\mathrm d}{\mathrm ds}\phi(X(s))\ds=0 .
	\]
	For the fixed immersion $X$, there is a constant $C=C(X)$, independent
	of the center $y$ and the radius $a$, such that
	\begin{equation}\label{eq:growth}
		\mu(X^{-1}(B_a(y)))\le C a^2,\qquad
		\lambda(X^{-1}(B_a(y)))\le C a
		\qquad (y\in\R^n,\ 0<a\le1).
	\end{equation}
	By compactness, we can cover $\Sigma$ by finitely many graphical
	patches (half-patches at the boundary) on which the projections
	onto the respective tangent planes have bounded inverse Jacobians.
	Each projection maps $B_a(y)$ into a disk of radius $a$. Summing
	over the patches, we obtain the area bound $C_2 a^2$. Applying
	the same argument to the boundary curves, we obtain the length
	bound $C_1 a$. Both constants depend only on the covers and the
	inverse Jacobian bounds. Since $a\le1$, we have
	\[
	\lambda(X^{-1}(B_a(y)))\le C_1 a+\|\HH\|_\infty C_2 a^2
	\le (C_1+C_2\|\HH\|_\infty)a.
	\]
	Thus we may take $C=\max\{C_2,C_1+C_2\|\HH\|_\infty\}$ in~\eqref{eq:growth}.
	
	For each fixed $p\in\Sigma$, by~\eqref{eq:growth} we have
	$\mu(X^{-1}(X(p)))=\lambda(X^{-1}(X(p)))=0$.
	By Fubini's theorem, the set of pairs with $r(x,p)=0$ is null for
	$\mu\otimes\mu$, $\mu\otimes\lambda$ and $\lambda\otimes\lambda$,
	even when sheets coincide. This justifies the convention following
	\eqref{eq:chord}, since $\ds_\Ga\le\dd\lambda$.
	On $2^{-j-1}\le r(x,p)<2^{-j}$, we have $\frac{1}{r(x,p)}\le 2^{j+1}$.
	Summing~\eqref{eq:growth} over these annuli, we obtain
	\[
	\int_\Sigma\frac{1}{r(x,p)}\dmu(x)
	\le A+\sum_{j=0}^\infty 2^{j+1}C\,2^{-2j}=A+4C
	\qquad(p\in\Sigma).
	\]
	
	With $r(x,p)$ and $e(x,p)$ as in~\eqref{eq:chord}, we extend
	\eqref{eq:introJE} to general immersions by setting
	\begin{equation}\label{eq:JE}
		\begin{split}
			J&=\int_\Sigma\int_\Sigma
			\frac{-N(p)\cdot e(x,p)}{r(x,p)}\dmu(x)\dl(p),\\
			E&=\iint_{\Sigma\times\Sigma}
			\big(B(x)\cdot e(x,p)\big)\big(B(p)\cdot e(x,p)\big)\dl(x)\dl(p) .
		\end{split}
	\end{equation}
	
	Since $B\dl=\tau\ds_\Ga$, only $\Ga\times\Ga$ contributes to $E$.
	In $J$, the interior part of $-N(p)\dl(p)$ is $\HH(p)\dmu(p)$,
	and we integrate in $x$ over the whole surface. Our goal is to prove
	\begin{equation}\label{eq:target}
		4\pi A\le J+E\le M^2 .
	\end{equation}
	For the lower bound, we use $B\dl=\tau\ds_\Ga$ to relate $E$ to the
	winding number of the projected boundary. As we show in \Sec{sec:lower},
	for every regular value $y$ of $P\circ X$ outside $P(X(\Ga))$, the
	total winding number about $y$ and the number of preimages of $y$
	have the same parity, even if $\Sigma$ is nonorientable.
	For the upper bound, we need only \eqref{eq:fv}--\eqref{eq:closed},
	the growth estimates and the pointwise constraints on $N,B$.
	We use this distinction in \Sec{sec:weighted}.
	
	\section{Planar projections and the lower bound}\label{sec:lower}
	
	\noindent\emph{The Gaussian matrix.}
	Let $P\colon\R^n\to\R^2$ be a random linear map. In the standard bases
	we write
	\[
	P=(g_{ij})=\begin{pmatrix}
		g_{11}&\cdots&g_{1n}\\
		g_{21}&\cdots&g_{2n}
	\end{pmatrix}
	=\begin{pmatrix}g_1^{\trans}\\g_2^{\trans}\end{pmatrix},
	\qquad
	Pv=\begin{pmatrix}g_1\cdot v\\g_2\cdot v\end{pmatrix}
	\quad(v\in\R^n).
	\]
	All $2n$ entries $g_{ij}$ are mutually independent. Each has the standard
	normal distribution $\mathcal N(0,1)$ with mean zero, variance one and
	density $\varphi(t)=\frac{1}{\sqrt{2\pi}}\exp\!\left(-\frac{t^2}{2}\right)$. Thus $g_1,g_2$ are
	independent standard Gaussian vectors in $\R^n$.
	
	We denote expectation with respect to $P$ by $\E$. For every nonnegative
	measurable or integrable function $F$ on $\R^{2\times n}$, we have
	\[
	\E[F(P)]=\frac{1}{(2\pi)^n}
	\int_{\R^n\times\R^n}F(P)\,\exp\!\left(-\frac{|g_1|^2+|g_2|^2}{2}\right)\dd g_1\dd g_2 .
	\]
	This law is invariant under orthogonal changes of coordinates in $\R^n$.
	The map $P$ need not be an orthogonal projection.
	
	\smallskip
	\noindent\emph{The projected surface for a fixed matrix.}
	We now fix an arbitrary $P\in\R^{2\times n}$, with no rank assumption.
	We use the same matrix at every point of $\Sigma$ and set
	\[
	Y=P\circ X,\qquad m_P(y)=\#Y^{-1}(y),\qquad D_x(P)=|\det(P|_{T_x})|,
	\]
	where the determinant is computed in any orthonormal basis of $T_x$.
	Since $dY_x=P\circ dX_x$ and $dX_x$ is an isometry onto $T_x$,
	$D_x(P)$ is the area Jacobian of $Y$. An interior point $x$ is regular
	precisely when $D_x(P)>0$. We exclude the boundary image $Y(\Ga)$
	and the critical values of $Y|_{\operatorname{int}\Sigma}$.
	Both sets have planar measure zero by Sard's theorem, since
	$Y|_\Ga$ has rank at most one.
	
	To average over $P$, we first check joint measurability in $(P,y)$.
	The excluded pairs $(P,y)$ form the union
	\[
	\big\{(P,PX(x)):P\in\R^{2\times n},\ x\in\Ga\big\}
	\ \cup\
	\big\{(P,PX(x)):P\in\R^{2\times n},\ x\in\Sigma,\ D_x(P)=0\big\}.
	\]
	The first set contains $(P,PX(x))$ for every $x\in\Ga$, even when $D_x(P)>0$.
	Thus allowing $x$ to range over all of $\Sigma$ in the second set
	does not enlarge the union. Both sets are closed. Indeed, for any
	convergent sequence in either set, compactness of $\Ga$ or $\Sigma$
	provides a convergent subsequence of the corresponding points $x$.
	By continuity of $(P,x)\mapsto PX(x)$ and $(P,x)\mapsto D_x(P)$,
	the limiting pair belongs to the same set.
	For every remaining pair, the fiber is discrete and compact, hence
	finite. By the implicit function theorem, near each preimage we have
	a unique smooth branch $x=x(P,y)$ of $PX(x)=y$. Outside disjoint
	open neighborhoods of the preimages, $|PX-y|$ is bounded away from
	zero by compactness, so nearby pairs have no further preimages.
	Setting $m_P$ and the weighted counts of \Sec{sec:weighted} to zero
	on the excluded set, we obtain jointly measurable versions.
	
	\smallskip
	\noindent\emph{The mean projected area.}
	For each fixed $P$, the area formula reads
	\[
	\int_{\R^2}m_P(y)\dd y=\int_\Sigma D_x(P)\dmu(x).
	\]
	We now fix $x\in\Sigma$ and average $D_x(P)$ over $P$. We extend an
	orthonormal basis of $T_x$ to one of $\R^n$.
	By rotational invariance, the two rows $a,b$ of $P|_{T_x}$ in this
	basis are independent standard Gaussian vectors in $\R^2$. For $a\ne0$, we have
	\[
	D_x(P)=|a|\,|b\cdot n_a|,\qquad n_a=\frac{(-a_2,a_1)}{|a|}.
	\]
	For fixed $a\ne0$, the component $b\cdot n_a$ is standard normal.
	Integrating first in $b$, we obtain
	\[
	\E\big[|b\cdot n_a|\mid a\big]
	=\int_\R |t|\varphi(t)\dd t
	=\frac{2}{\sqrt{2\pi}}\int_0^\infty t \exp\!\left(-\frac{t^2}{2}\right)\dd t
	=\sqrt{\frac{2}{\pi}} .
	\]
	Using polar coordinates and integrating by parts, we obtain
	\[
	\E|a|=\frac{1}{2\pi}\int_{\R^2}|a| \exp\!\left(-\frac{|a|^2}{2}\right)\dd a
	=\int_0^\infty s^2 \exp\!\left(-\frac{s^2}{2}\right)\dd s
	=\int_0^\infty \exp\!\left(-\frac{s^2}{2}\right)\dd s
	=\sqrt{\frac{\pi}{2}} .
	\]
	The conditional expectation is constant for $a\ne0$, and $a=0$
	has probability zero. Averaging over $a$, we obtain
	\[
	\E[D_x(P)]=\sqrt{\frac{2}{\pi}}\,\E[|a|]
	=\sqrt{\frac{2}{\pi}}\sqrt{\frac{\pi}{2}}=1 .
	\]
	Taking the expectation over $P$ in the area formula and applying
	Tonelli's theorem to the nonnegative function $(P,x)\mapsto D_x(P)$,
	we obtain
	\begin{equation}\label{eq:first}
		\E\int_{\R^2}m_P(y)\dd y
		=\E\int_\Sigma D_x(P)\dmu(x)
		=\int_\Sigma \E[D_x(P)]\dmu(x)=A .
	\end{equation}
	
	\subsection{One Gaussian identity for both counts}
	Both counts will be realized as multiplicities, one unsigned and
	the other signed. Squaring a multiplicity pairs points with the
	same image. We regularize this constraint with a Gaussian and
	represent oriented area elements by skew-symmetric matrices.
	For $u,v\in\R^n$, we set $K(u,v)=uv^{\trans}-vu^{\trans}$. For any
	skew-symmetric matrix $K$, we define $\det\nolimits_P K:=g_1^{\trans}K g_2$. Then
	\[
	\det\nolimits_P K(u,v)
	=(g_1\cdot u)(g_2\cdot v)-(g_1\cdot v)(g_2\cdot u)
	=\det(Pu,Pv).
	\]
	For $K=K(u,v)$ with $u,v$ orthonormal, $KK^{\trans}$ is the projection
	onto their span. For $\varepsilon>0$, we use the planar Gaussian density
	$\gamma_\varepsilon(y)=\frac{1}{2\pi\varepsilon^2}\exp\!\left(-\frac{|y|^2}{2\varepsilon^2}\right)$
	with covariance $\varepsilon^2\Id_2$. For an arbitrary vector $z\in\R^n$, we set
	\[
	\rho=\sqrt{|z|^2+\varepsilon^2},\qquad
	\Phi_\varepsilon(z)=\log\rho,\qquad
	D^2\Phi_\varepsilon(z)=\frac{\Id_n}{\rho^2}-\frac{2zz^{\trans}}{\rho^4}.
	\]
	
	\begin{lemma}\label{lem:Gaussian}
		For $z\in\R^n$, $\varepsilon>0$ and any two skew-symmetric $n\times n$ matrices $K,K'$,
		\begin{equation}\label{eq:Gaussian}
			2\pi\,\E[\gamma_\varepsilon(Pz)\,\det\nolimits_P K\,\det\nolimits_P K']
			=D^2\Phi_\varepsilon(z):(K{K'}^{\trans}).
		\end{equation}
	\end{lemma}
	
	\begin{proof}
		\proofstep{1}{The weighted density}
		Choose orthonormal coordinates with $z=|z| e_1$ and express $K,K'$
		in the same basis. If $z=0$, any orthonormal basis will do.
		By rotational invariance, the entries of $P$ in these coordinates
		are still independent standard normal variables.
		
		Since $Pz=|z|(g_{11},g_{21})^{\trans}$, we have
		\[
		2\pi\rho^2\gamma_\varepsilon(Pz)
		=\prod_{\alpha=1}^2\left[
		\frac{\rho}{\varepsilon}
		\exp\!\left(-\frac{|z|^2g_{\alpha1}^2}{2\varepsilon^2}\right)\right].
		\]
		Each factor changes only the first coordinate of its row. Indeed,
		using $\rho^2=|z|^2+\varepsilon^2$, we find
		\[
		\frac{\rho}{\varepsilon}\exp\!\left(-\frac{|z|^2t^2}{2\varepsilon^2}\right)\varphi(t)
		=\frac{\rho}{\sqrt{2\pi}\,\varepsilon}
		\exp\!\left(-\frac{\rho^2t^2}{2\varepsilon^2}\right).
		\]
		This is a probability density with mean zero and variance
		$\frac{\varepsilon^2}{\rho^2}$. Thus
		\[
		\widetilde{\E}[F(P)]
		:=2\pi\rho^2\,\E[\gamma_\varepsilon(Pz)F(P)]
		\]
		is expectation with respect to a probability measure under which
		the entries of $P$ remain independent and centered. For $\alpha=1,2$,
		\[
		\widetilde{\E}[g_{\alpha i}g_{\alpha k}]=c_i\delta_{ik},
		\qquad c_1=\frac{\varepsilon^2}{\rho^2},\qquad c_i=1\quad(i>1).
		\]
		
		\smallskip
		\proofstep{2}{The determinant product}
		Expanding $\det\nolimits_P K=\sum_{i,j}g_{1i}K_{ij}g_{2j}$ and
		using the independence of the rows, we obtain
		\begin{align*}
			\widetilde{\E}[\det\nolimits_P K\,\det\nolimits_P K']
			&=\sum_{i,j,k,\ell} K_{ij}K'_{k\ell}\,
			\widetilde{\E}[g_{1i}g_{1k}]\,
			\widetilde{\E}[g_{2j}g_{2\ell}]\\
			&=\sum_{i,j,k,\ell} K_{ij}K'_{k\ell}\,c_i\delta_{ik}\,c_j\delta_{j\ell}
			=\sum_{i,j} c_i c_j K_{ij}K'_{ij}.
		\end{align*}
		The weight $c_i c_j$ equals one unless $i=1$ or $j=1$.
		By skew-symmetry, we have $K_{11}=K'_{11}=0$ and
		$K_{1i}K'_{1i}=K_{i1}K'_{i1}$, so the row and column contribute
		equal corrections to $K:K'$. Thus
		\[
		\sum_{i,j} c_i c_j K_{ij}K'_{ij}
		= K:K'-2(1-c_1)\sum_{i>1}K_{i1}K'_{i1}
		= K:K'-\frac{2}{\rho^2}(Kz)\cdot(K'z),
		\]
		where we used $1-c_1=\frac{|z|^2}{\rho^2}$ and $z=|z| e_1$.
		
		Finally, we have $\Id_n:(K{K'}^{\trans})=K:K'$ and, by skew-symmetry,
		\[
		(zz^{\trans}):(K{K'}^{\trans})
		=(K^{\trans}z)\cdot({K'}^{\trans}z)=(Kz)\cdot(K'z).
		\]
		Dividing the weighted expectation by $\rho^2$, we conclude that
		\[
		2\pi\,\E[\gamma_\varepsilon(Pz)\,\det\nolimits_P K\,\det\nolimits_P K']
		=\frac{K:K'}{\rho^2}-\frac{2(Kz)\cdot(K'z)}{\rho^4}
		=D^2\Phi_\varepsilon(z):(K{K'}^{\trans}).\qedhere
		\]
	\end{proof}
	
	\subsection{The unsigned multiplicity}
	In this section $\|\cdot\|_p$ denotes the $L^p(\R^2)$ norm
	and $*$ denotes convolution on $\R^2$.
	Both counts use the following limit. If $u_P(y)$ is jointly measurable and $u_P\in L^1(\R^2)$ for almost every $P$, then
	\begin{equation}\label{eq:limit}
		\lim_{\varepsilon\to0}\E\|\gamma_{\frac{\varepsilon}{\sqrt{2}}}*u_P\|_2^2
		=\E\|u_P\|_2^2
		\quad\text{in }[0,\infty].
	\end{equation}
	Indeed, the convolution converges to $u_P(y)$ at every Lebesgue
	point of $u_P$. Applying Fatou's lemma on the product space, we obtain
	\[
	\E\|u_P\|_2^2\le
	\liminf_{\varepsilon\to0}\E\|\gamma_{\frac{\varepsilon}{\sqrt{2}}}*u_P\|_2^2 .
	\]
	When the left side is finite, we obtain the reverse bound on the
	limit superior by Young's inequality,
	\[
	\|\gamma_{\frac{\varepsilon}{\sqrt{2}}}*u_P\|_2
	\le\|\gamma_{\frac{\varepsilon}{\sqrt{2}}}\|_1\|u_P\|_2=\|u_P\|_2 .
	\]
	
	\begin{lemma}[Unsigned multiplicity]\label{lem:mult}
		Under the hypotheses of Theorem~\ref{thm:main}, we have
		\begin{equation}\label{eq:mult}
			2\pi\,\E\int_{\R^2}m_P(y)^2\dd y\le J .
		\end{equation}
	\end{lemma}
	
	\begin{proof}
		\proofstep{1}{First variation in the second variable}
		For $\varepsilon>0$, we regularize $J$ in~\eqref{eq:JE} by setting
		\[
		J_\varepsilon
		:=\iint_{\Sigma\times\Sigma}
		\frac{-N(p)\cdot\big(X(x)-X(p)\big)}
		{r(x,p)^2+\varepsilon^2}\dmu(x)\dl(p) .
		\]
		Fix $x\in\Sigma$ and consider the smooth ambient vector field
		\[
		Z_x(q)=\nabla_q\big[\Phi_\varepsilon(X(x)-q)\big]
		=\frac{q-X(x)}{|X(x)-q|^2+\varepsilon^2},
		\qquad q\in\R^n .
		\]
		Differentiating in $q$ and evaluating at $q=X(p)$, we obtain
		\begin{align*}
			Z_x(X(p))&=-\frac{X(x)-X(p)}{r(x,p)^2+\varepsilon^2},\\
			DZ_x(X(p))&=\frac{\Id_n}{r(x,p)^2+\varepsilon^2}
			-\frac{2\big(X(x)-X(p)\big)\big(X(x)-X(p)\big)^{\trans}}
			{(r(x,p)^2+\varepsilon^2)^2}\\
			&=D^2\Phi_\varepsilon(X(x)-X(p)).
		\end{align*}
		Applying~\eqref{eq:fv} in $p$ and using the trace identity in
		\Sec{sec:setup}, we obtain
		\begin{align*}
			\int_\Sigma\frac{-N(p)\cdot\big(X(x)-X(p)\big)}{r(x,p)^2+\varepsilon^2}\dl(p)
			&=\int_\Sigma\tr_{T_p}DZ_x(X(p))\dmu(p)\\
			&=\int_\Sigma D^2\Phi_\varepsilon(X(x)-X(p)):\Pi_p\dmu(p).
		\end{align*}
		We integrate in $x$ over $\Sigma$ with respect to $\dmu(x)$.
		For fixed $\varepsilon>0$, both kernels are bounded, so Fubini's
		theorem applies. Since $D^2\Phi_\varepsilon$ is even, interchanging
		$x$ and $p$ on the right replaces $\Pi_p$ by $\Pi_x$ without changing
		the integral. Averaging the two expressions, we obtain
		\begin{equation}\label{eq:potential}
			J_\varepsilon=\frac{1}{2}\iint_{\Sigma\times\Sigma}
			D^2\Phi_\varepsilon(X(x)-X(p)):(\Pi_x+\Pi_p)\dmu(x)\dmu(p) .
		\end{equation}
		
		\smallskip
		\proofstep{2}{Comparison with the projected multiplicity}
		For an orthonormal basis $u,v$ of $T_x$, we apply~\eqref{eq:Gaussian}
		to the vector $X(x)-X(p)$ and the matrices $K=K'=K(u,v)$.
		Since $KK^{\trans}=\Pi_x$, $(\det\nolimits_P K)^2=D_x(P)^2$ and
		$P(X(x)-X(p))=Y(x)-Y(p)$, we obtain
		\[
		D^2\Phi_\varepsilon(X(x)-X(p)):\Pi_x
		=2\pi\,\E[\gamma_\varepsilon(Y(x)-Y(p))D_x(P)^2].
		\]
		Using the corresponding identity at $p$ in~\eqref{eq:potential}
		and applying Tonelli's theorem, we find
		\[
		J_\varepsilon=\pi\iint_{\Sigma\times\Sigma}
		\E\big[\gamma_\varepsilon(Y(x)-Y(p))(D_x(P)^2+D_p(P)^2)\big]\dmu(x)\dmu(p) .
		\]
		To compare this integral with the sheet count, we apply the area formula and obtain
		\[
		(\gamma_{\frac{\varepsilon}{\sqrt{2}}}*m_P)(y)
		=\int_\Sigma\gamma_{\frac{\varepsilon}{\sqrt{2}}}(y-Y(x))D_x(P)\dmu(x) .
		\]
		For $u,v\in\R^2$, we complete the square,
		\[
		|y-u|^2+|y-v|^2=2\left|y-\frac{u+v}{2}\right|^2+
		\frac{1}{2}|u-v|^2 .
		\]
		Taking $u=Y(x)$ and $v=Y(p)$ and integrating the Gaussian, we find
		\[
		\int_{\R^2}\gamma_{\frac{\varepsilon}{\sqrt{2}}}(y-Y(x))
		\gamma_{\frac{\varepsilon}{\sqrt{2}}}(y-Y(p))\dd y
		=\gamma_\varepsilon(Y(x)-Y(p)).
		\]
		Squaring the convolution and integrating over $\R^2$, we obtain
		\[
		\|\gamma_{\frac{\varepsilon}{\sqrt{2}}}*m_P\|_2^2
		=\iint_{\Sigma\times\Sigma}\gamma_\varepsilon(Y(x)-Y(p))D_x(P)D_p(P)\dmu(x)\dmu(p) .
		\]
		Taking expectations and using $D_x(P)^2+D_p(P)^2-2D_x(P)D_p(P)=(D_x(P)-D_p(P))^2$,
		we conclude that
		\begin{equation}\label{eq:gap}
			\begin{aligned}
				&J_\varepsilon-2\pi\,\E\|\gamma_{\frac{\varepsilon}{\sqrt{2}}}*m_P\|_2^2\\
				&\qquad=\pi\iint_{\Sigma\times\Sigma}
				\E\big[\gamma_\varepsilon(Y(x)-Y(p))(D_x(P)-D_p(P))^2\big]\dmu(x)\dmu(p)\ge0 .
			\end{aligned}
		\end{equation}
		
		\smallskip
		\proofstep{3}{Passing to the limit}
		For $r(x,p)>0$, we have
		\[
		\left|\frac{N(p)\cdot\big(X(x)-X(p)\big)}{r(x,p)^2+\varepsilon^2}\right|
		\le\frac{r(x,p)}{r(x,p)^2+\varepsilon^2}\le\frac{1}{r(x,p)} .
		\]
		By the uniform bound in \Sec{sec:setup}, we have
		\[
		\iint_{\Sigma\times\Sigma}\frac{1}{r(x,p)}\dmu(x)\dl(p)\le (A+4C)M .
		\]
		By dominated convergence, $J_\varepsilon\to J$. By the area formula,
		$m_P\in L^1(\R^2)$. Combining~\eqref{eq:limit} and~\eqref{eq:gap}, we obtain
		\[
		2\pi\,\E\|m_P\|_2^2
		=\lim_{\varepsilon\to0}2\pi\,\E\|\gamma_{\frac{\varepsilon}{\sqrt{2}}}*m_P\|_2^2
		\le\lim_{\varepsilon\to0}J_\varepsilon=J .\qedhere
		\]
	\end{proof}
	
	\noindent\emph{Why we return to the mixed integral.} On an embedded planar disk
	the kernel in~\eqref{eq:potential} is
	$\frac{2\varepsilon^2}{(r(x,p)^2+\varepsilon^2)^2}$. It tends to zero off
	the diagonal. Yet, for $R>0$, we have
	\[
	\int_0^R\frac{4\pi\varepsilon^2 t}{(t^2+\varepsilon^2)^2}\dd t
	=\frac{2\pi R^2}{R^2+\varepsilon^2}.
	\]
	For each interior point $p$, comparison with disks centered at $X(p)$ yields
	\[
	\lim_{\varepsilon\to0}\int_\Sigma
	\frac{2\varepsilon^2}{(r(x,p)^2+\varepsilon^2)^2}\dmu(x)=2\pi .
	\]
	
	\subsection{The winding number}
	Let $\omega_P(y)$ be the sum of the winding numbers about $y$ of the
	projected boundary curves, with the orientations chosen
	in~\eqref{eq:frame}. For $y\notin Y(\Ga)$, integrating the change
	in polar angle along each curve, we obtain
	\[
	\omega_P(y)=\frac{1}{2\pi}\int_\Ga
	\frac{\det\big(Y(x)-y,P\tau(x)\big)}{|Y(x)-y|^2}\ds(x) .
	\]
	This expression is continuous in $(P,y)$ off the closed set
	$\{(P,y):y\in Y(\Ga)\}$, on which we set $\omega_P(y)=0$.
	We first recall the two forms of the boundary degree formula used below.
	
	\begin{lemma}[Boundary degree]\label{lem:degree}
		Let $F\colon S\to\R^2$ be a smooth map of a compact surface and let
		$y\notin F(\partial S)$ be a regular value. If $S$ is oriented, the
		winding number of $F|_{\partial S}$ with the induced orientations
		is the sum of the local signs over $F^{-1}(y)$. For any $S$ and
		any orientations of its boundary circles, the winding number is
		congruent to $\#F^{-1}(y)$ modulo two.
	\end{lemma}
	
	\begin{proof}
		By the inverse function theorem and compactness, the preimage of a
		sufficiently small closed disk about $y$ consists of disjoint disks $D_q$, one about each $q\in F^{-1}(y)$, mapped
		diffeomorphically onto that disk. Set
		\[
		S'=S\setminus\bigcup_{q\in F^{-1}(y)}\operatorname{int}D_q,
		\qquad h=\frac{F-y}{|F-y|}\colon S'\to S^1 .
		\]
		If $S$ is oriented, let $c$ be a singular $2$-chain representing
		the relative fundamental class of $(S',\partial S')$, with
		$\partial c$ supported on $\partial S'$. The chain map $h_\#$ commutes with
		the boundary operator. Thus $h_\#(\partial c)=\partial(h_\#c)$
		represents zero in $H_1(S^1)$, so the total degree on
		$\partial S'$ is zero. The new boundary circles have
		the opposite orientations to the $\partial D_q$, so
		\[
		0=\deg(h|_{\partial S'})
		=\operatorname{wind}(F|_{\partial S},y)
		-\sum_{q\in F^{-1}(y)}\operatorname{sgn}\det dF_q .
		\]
		With coefficients modulo two, $(S',\partial S')$ has a relative
		fundamental class even when $S$ is nonorientable. Each new circle
		contributes one and reversing a boundary orientation has no effect. Hence
		\[
		0\equiv\operatorname{wind}(F|_{\partial S},y)+\#F^{-1}(y)\pmod 2 .
		\qedhere
		\]
	\end{proof}
	
	We give a direct proof of a Gaussian version of the secant identity of
	Banchoff and Pohl~\cite[Theorem~4 and Proposition~5, $m=1$]{BP}.
	
	\begin{lemma}[Second moment of the winding number]\label{lem:wind}
		Under the hypotheses of Theorem~\ref{thm:main}, choose an orientation
		on each boundary component. For the corresponding winding number
		$\omega_P$ and the integral $E$ defined in~\eqref{eq:JE}, we have
		\begin{equation}\label{eq:wind}
			2\pi\,\E\|\omega_P\|_2^2=E .
		\end{equation}
	\end{lemma}
	
	\begin{proof}
		\proofstep{1}{The winding number as a signed count on the cone}
		We parametrize each boundary component by arclength $s$ in its
		chosen direction. On $\Omega=[0,1]\times\Ga$ with the product metric,
		orientation $\mathrm dt\wedge\mathrm ds$ and measure
		$\dd a=\mathrm dt\dd s$, we set
		\[
		U(t,s)=tX(s),\qquad K_a=K(\partial_t U,\partial_s U),
		\qquad a=(t,s).
		\]
		We use the product measure even where $U$ has rank less than two.
		The end $t=0$ maps to a point, and $t=1$ carries the chosen orientation.
		Applying Stokes' theorem to a smooth ambient one-form
		$\eta=\sum_j\eta_j\dd x_j$, we obtain
		\begin{equation}\label{eq:stokes}
			\int_\Sigma\eta_{X(x)}(B(x))\dl(x)
			=\int_\Omega U^*(\mathrm d\eta)
			=\int_\Omega\sum_{i,j}(K_a)_{ij}\,\partial_i\eta_j(U(a))\dd a .
		\end{equation}
		For a regular value $y$ of $PU$ outside $Y(\Ga)\cup\{0\}$,
		Lemma~\ref{lem:degree} identifies the signed count with the winding
		number, since the constant end contributes zero. Thus
		\[
		\omega_P(y)=\sum_{a\in(PU)^{-1}(y)}
		\operatorname{sgn}(\det\nolimits_P K_a).
		\]
		By the signed area formula, we have the identity of measures on $\R^2$
		\begin{equation}\label{eq:density}
			\omega_P(y)\dd y=(PU)_\#(\det\nolimits_P K_a\dd a).
		\end{equation}
		Here $(PU)_\#$ denotes pushforward by $PU$. Since $\partial_t U=X$
		and $\partial_s U=t\tau$, the area of the parallelogram spanned by
		$X$ and $t\tau$ is at most $t|X|$. By Cauchy--Schwarz on exterior products,
		\[
		\|\omega_P\|_1\le\int_\Omega|\det\nolimits_P K_a|\dd a
		\le\frac{1}{2} L\|X\|_\infty |g_1||g_2|.
		\]
		
		\smallskip
		\proofstep{2}{Two applications of Stokes' theorem}
		Fix $\varepsilon>0$. For $\lambda$-almost every $p$, we apply~\eqref{eq:closed} to the function
		\[
		q\longmapsto \big((q-X(p))\cdot B(p)\big)\Phi_\varepsilon(q-X(p)).
		\]
		By the product rule and~\eqref{eq:chord}, we have
		\begin{align*}
			0={}&\int_\Sigma \Phi_\varepsilon(X(x)-X(p))\,B(x)\cdot B(p)\dl(x)\\
			&+\int_\Sigma\frac{r(x,p)^2}{r(x,p)^2+\varepsilon^2}
			\big(B(x)\cdot e(x,p)\big)\big(B(p)\cdot e(x,p)\big)\dl(x).
		\end{align*}
		Integrating in $p$ over $\Sigma$ against $\dl(p)$ and
		applying~\eqref{eq:stokes} first in $x$ and then in $p$ with the
		same component index $j$, we obtain
		\begin{equation}\label{eq:stokes2}
			\begin{aligned}
				E_\varepsilon
				&:=\iint_{\Sigma\times\Sigma}
				\frac{r(x,p)^2}{r(x,p)^2+\varepsilon^2}
				\big(B(x)\cdot e(x,p)\big)\big(B(p)\cdot e(x,p)\big)\dl(x)\dl(p)\\
				&=-\iint_{\Sigma\times\Sigma}\Phi_\varepsilon(X(x)-X(p))\,B(x)\cdot B(p)\dl(x)\dl(p)\\
				&=-\int_\Omega\int_\Sigma\sum_{i,j}
				(K_a)_{ij}\,\partial_i\Phi_\varepsilon(U(a)-X(p))B_j(p)\dl(p)\dd a\\
				&=\iint_{\Omega\times\Omega}\sum_{i,j,k}
				(K_a)_{ij}(K_b)_{kj}\,\partial_{ik}\Phi_\varepsilon(U(a)-U(b))\dd a\dd b\\
				&=\iint_{\Omega\times\Omega}D^2\Phi_\varepsilon(U(a)-U(b)):
				(K_aK_b^{\trans})\dd a\dd b .
			\end{aligned}
		\end{equation}
		The sign changes in the second application because
		$\partial_{q_k}[\partial_i\Phi_\varepsilon(U(a)-q)]
		=-\partial_{ik}\Phi_\varepsilon(U(a)-q)$.
		
		\smallskip
		\proofstep{3}{Gaussian averaging and passage to the limit}
		By~\eqref{eq:Gaussian} and the pushforward identity~\eqref{eq:density},
		we have
		\begin{align*}
			E_\varepsilon
			&=2\pi\,\E\iint_{\Omega\times\Omega}\gamma_\varepsilon(PU(a)-PU(b))\,
			\det\nolimits_P K_a\,\det\nolimits_P K_b\dd a\dd b\\
			&=2\pi\,\E\iint_{\R^2\times\R^2}\gamma_\varepsilon(y-y')\,
			\omega_P(y)\omega_P(y')\dd y\dd y'\\
			&=2\pi\,\E\|\gamma_{\frac{\varepsilon}{\sqrt{2}}}*\omega_P\|_2^2 .
		\end{align*}
		
		For fixed $\varepsilon>0$, Step~1 bounds both absolute integrals by
		\[
		\|\gamma_\varepsilon\|_\infty
		\left(\int_\Omega|\det\nolimits_P K_a|\dd a\right)^2
		\le \frac{1}{4}\|\gamma_\varepsilon\|_\infty L^2\|X\|_\infty^2|g_1|^2|g_2|^2 .
		\]
		Thus Fubini's theorem applies since $\E[|g_1|^2|g_2|^2]=n^2$.
		Since $|B|\le1$ and $0\le \frac{r(x,p)^2}{r(x,p)^2+\varepsilon^2}\le1$,
		the integrand defining $E_\varepsilon$ is bounded in absolute value by one.
		By dominated convergence, $E_\varepsilon\to E$.
		Applying~\eqref{eq:limit}, we obtain~\eqref{eq:wind}.
	\end{proof}
	
	\subsection{The parity argument}
	We apply the second part of Lemma~\ref{lem:degree} to $Y=PX$
	on the original surface. For every regular value $y\notin Y(\Ga)$,
	\[
	\omega_P(y)\equiv m_P(y)\pmod 2 .
	\]
	When $m_P=1$, we have $\omega_P^2\ge1$. Otherwise $m_P^2\ge2m_P$.
	Combining Lemmas~\ref{lem:mult} and~\ref{lem:wind} with~\eqref{eq:first}, we obtain
	\begin{equation}\label{eq:lower}
		J+E\ge 2\pi\,\E\int_{\R^2}(m_P^2+\omega_P^2)\dd y
		\ge 4\pi\,\E\int_{\R^2}m_P\dd y=4\pi A .
	\end{equation}
	
	\section{A pair of vector fields for the upper bound}\label{sec:upper}
	
	To prove $J+E\le M^2$, we apply the first variation formula in the
	$x$ variable of $J$. Both integrals then have the same measure
	$\dl(x)\dl(p)$. The two integrands pair with $N(x)$ and $B(x)$,
	respectively. We estimate them together to exploit the orthogonality
	of these vectors.
	
	For an $n\times2$ matrix $D=[G,V]$ with columns $G,V$, let
	$\sigma_1\ge\sigma_2\ge0$ be its singular values, the square roots of
	the eigenvalues of $D^{\trans}D$. Its \emph{nuclear norm} and
	\emph{operator norm} are
	\[
	\normn{D}=\sigma_1+\sigma_2,\qquad \|D\|_{\op}=\sigma_1.
	\]
	The nuclear norm is the maximum over orthonormal frames,
	\[
	\normn{[G,V]}=\max_{\substack{|u|=|v|=1\\u\perp v}}
	\big(u\cdot G+v\cdot V\big).
	\]
	Indeed, by the singular value decomposition $D=\sum_{j=1}^2\sigma_j u_jv_j^{\trans}$,
	for every $n\times2$ matrix $F$ we have
	\[
	F:D=\sum_{j=1}^2\sigma_j u_j\cdot Fv_j
	\le \|F\|_{\op}\normn{D}.
	\]
	Equality holds for the isometry $F$ defined by $Fv_j=u_j$.
	By~\eqref{eq:frame}, $\|[N(x),B(x)]\|_{\op}=1$, so
	\[
	N(x)\cdot G+B(x)\cdot V\le\normn{[G,V]}.
	\]
	
	\subsection{The disk and the choice of fields}
	We fix $p$ where $N,B$ are defined and write $N=N(p)$ and $B=B(p)$.
	The pointwise estimates will hold for any pair satisfying $|N|=1$, $N\cdot B=0$ and $|B|\le1$.
	For $z\in\R^n\setminus\{0\}$, we set
	\[
	\theta=\frac{z}{|z|},\qquad t=-\theta\cdot N,\qquad
	s=\sqrt{1-t^2}=|N+t\theta|,\qquad t_+=\max\{t,0\}.
	\]
	At $z=X(x)-X(p)$, we have $\theta=e(x,p)$ and $\frac{t}{|z|}=\frac{-N(p)\cdot e(x,p)}{r(x,p)}$,
	the integrand of $J$. For some $k>0$, we seek fields satisfying
	\[
	\tr_S DG(z)\ge\frac{kt}{|z|}\quad\text{for every two-plane }S,
	\qquad \normn{[G(z),V(z)]}\le k .
	\]
	By~\eqref{eq:fv}, integrating $N(x)\cdot G(z)$ against $\dl(x)\dl(p)$
	will then bound $kJ$ from above. The integrand of $kE$ is already
	$B(x)\cdot[k(\theta\cdot B)\theta]$. By~\eqref{eq:closed}, we may
	subtract a gradient from $k(\theta\cdot B)\theta$ without changing
	the integral. We justify both steps at $z=0$ in Proposition~\ref{prop:upper}.
	
	\smallskip
	\noindent\emph{The reflected frame.}
	Let $R_\theta=2\theta\theta^{\trans}-\Id_n$ be reflection in the line
	spanned by $\theta$. For distinct boundary points $x,p$ of a disk of
	radius $R$, the chord satisfies
	\[
	t=\frac{r(x,p)}{2R},\qquad
	\nu(x)=-R_\theta N,\qquad \tau(x)=R_\theta B .
	\]
	Indeed, reflection in the perpendicular bisector exchanges the endpoints
	and reverses orientation in the disk plane. Its linear part is $-R_\theta$.
	In particular, taking the inner product of $\tau(x)=R_\theta\tau(p)$
	with $\tau(x)$, we obtain
	\[
	2\big(\tau(x)\cdot e(x,p)\big)\big(\tau(p)\cdot e(x,p)\big)
	=1+\tau(x)\cdot\tau(p).
	\]
	Integrating over $\Ga\times\Ga$ and using $\int_\Ga\tau\ds=0$,
	we obtain $E=\frac{L^2}{2}$ on the disk.
	
	The fields $-\frac{k}{2} R_\theta N$ and $\frac{k}{2} R_\theta B$ thus
	attain the desired pairing $k$ on the disk. The first field fails the
	trace bound on tilted planes in dimension $n\ge3$. Indeed, take
	$\theta\perp N$, so $t=0$, and let $w$ be a unit vector orthogonal
	to both. For $S=\operatorname{span}\{\theta+N,w\}$, we have
	\[
	|z|\tr_S D\big(-\frac{k}{2} R_\theta N\big)
	=|z|\tr_S D\big(kt\theta+\frac{k}{2} N\big)=-\frac{k}{2} .
	\]
	
	\smallskip
	\noindent\emph{Matching the two fields on the disk.}
	We consider the family
	\[
	G=a(t)\theta+h(t)N,\qquad
	V=k(\theta\cdot B)\theta-\nabla_z\big[(z\cdot B)b(t)\big].
	\]
	The reflected fields correspond to $a=kt$ and $h=b=\frac{k}{2}$. We now
	allow all three coefficients to vary in $C^1([-1,1])$, with primes
	denoting derivatives in $t$. Since $|z|D_z\theta=\Id_n-\theta\theta^{\trans}$ and
	$|z|\nabla_z t=-(N+t\theta)$, for $|t|<1$ we obtain
	\begin{align*}
		|z|DG&=a(\Id_n-\theta\theta^{\trans})-(a'\theta+h'N)(N+t\theta)^{\trans},\\
		|z|\tr_{\operatorname{span}\{\theta,N\}}DG&=a-s^2h' .
	\end{align*}
	We hold $N$ and $B$ fixed when differentiating. In particular,
	\[
	\nabla_z\big[(z\cdot B)b(t)\big]=b(t)B-(\theta\cdot B)b'(t)(N+t\theta).
	\]
	We now evaluate the fields at a given $z$ with $B=\frac{\theta+tN}{s}$,
	the unit vector along the projection of $\theta$ onto $N^\perp$. In the orthonormal basis $\theta,\frac{N+t\theta}{s}$
	of the chord plane $\operatorname{span}\{\theta,N\}$, the coordinates of
	$N$ and $B$ are $(-t,s)$ and $(s,t)$. Thus
	\[
	D=[G,V]=\begin{pmatrix}a-th&s(k-b)\\sh&s^2b'-tb\end{pmatrix},
	\qquad [-R_\theta N,R_\theta B]=\begin{pmatrix}t&s\\s&-t\end{pmatrix}.
	\]
	The second matrix remains orthogonal if we replace $(t,s)$ by
	$(\alpha,\beta)$ with $\alpha^2+\beta^2=1$. Maximizing the pairing over these frames, we obtain
	\[
	\max_{\alpha^2+\beta^2=1}\big[\alpha(D_{11}-D_{22})+\beta(D_{12}+D_{21})\big]
	=\sqrt{(D_{11}-D_{22})^2+(D_{12}+D_{21})^2}\le\normn{D}.
	\]
	For each disk chord with $0<t<1$, we can orient the circle so that
	$B$ has the chosen sign. On a disk $J+E=L^2$. Thus, if both pointwise bounds hold,
	the nonnegative difference between $k$ and the reflected pairing
	has integral zero over $\Ga\times\Ga$. By continuity off the diagonal,
	the frame $(\alpha,\beta)=(t,s)$ must attain $k$ on every such chord.
	Since we also require $\normn{D}\le k$, equality in Cauchy--Schwarz forces
	\[
	(D_{11}-D_{22},D_{12}+D_{21})=k(t,s).
	\]
	The second component reads $s(k+h-b)=ks$, so $b=h$ on $(0,1)$.
	We use $b=h$ on all of $[-1,1]$. The first component then becomes
	$a-s^2h'$, precisely the scaled trace in the chord plane.
	
	\smallskip
	\noindent\emph{Choosing the coefficients.}
	The trace bound requires $a-s^2h'\ge kt$. Subject to this constraint,
	the lower bound $\sqrt{(a-s^2h')^2+k^2s^2}$ for $\normn{D}$ is smallest
	when
	\[
	a-s^2h'=kt_+ .
	\]
	This keeps the reflected pairing equal to $k$ on disk chords
	and sets the trace in the chord plane to zero for $t<0$.
	
	We choose $a(0)=1$, so $h'(0)=1$. On $t<0$, we try $a=\kappa h$
	with $\kappa>0$. Solving $(1-t^2)h'=\kappa h$, we obtain
	\[
	a(t)=\left(\frac{1+t}{1-t}\right)^{\frac{\kappa}{2}},
	\qquad h(t)=\frac{a(t)}{\kappa},\qquad a'(0)=\kappa .
	\]
	Since $a(t)$ vanishes like $(1+t)^{\frac{\kappa}{2}}$ at $-1$, the $C^1$
	condition requires $\kappa\ge2$. At $t=0$, we test the trace bound on
	the same tilted plane $S=\operatorname{span}\{\theta+N,w\}$ as above.
	Using $h'(0)=1$, we obtain
	\[
	0\le |z|\tr_S DG=1-\frac{1}{2} a'(0)=1-\frac{1}{2}\kappa .
	\]
	Thus $\kappa=2$ for $n\ge3$. We make the same choice for $n=2$.
	It follows that $h(0)=\frac{1}{2}$. On $t\ge0$, we take the affine extension $a=1+2t$
	matching the value and derivative at zero. Letting $t\to1$ in the
	trace equation, we obtain $k=a(1)=3$. Hence
	$h'=\frac{a-3t}{1-t^2}=\frac{1}{1+t}$ for $0\le t<1$.
	
	Collecting the two branches, we obtain
	\[
	h(t)=
	\begin{cases}
		\frac{1}{2}+\log(1+t),&t\ge0,\\[2pt]
		\frac{1+t}{2(1-t)},&t<0,
	\end{cases}
	\qquad
	a(t)=3t_++s^2h'(t)=
	\begin{cases}
		1+2t,&t\ge0,\\
		2h(t),&t<0 .
	\end{cases}
	\]
	Both are $C^1$ across zero. With $\phi(z)=(z\cdot B)h(t)$, we set
	\begin{equation}\label{eq:fields}
		\begin{aligned}
			G(z)&=a(t)\theta+h(t)N,\\
			V(z)&=3(\theta\cdot B)\theta-\nabla_z\phi(z)=(\theta\cdot B)\big[3\theta+h'(t)(N+t\theta)\big]-h(t)B .
		\end{aligned}
	\end{equation}
	Both fields are bounded, and $G$ is $C^1$ away from zero.
	
	\begin{lemma}\label{lem:trace}
		For every two-plane $S\subset\R^n$ and every $z\ne0$,
		\begin{equation}\label{eq:trace}
			\tr_S DG(z)\ge\frac{3t}{|z|}.
		\end{equation}
	\end{lemma}
	
	\begin{proof}
		\proofstep{1}{Reduction to the two smallest eigenvalues}
		Suppose $|t|<1$. By the formula for $|z|DG$, its symmetric part
		equals $a\Id$ on $\operatorname{span}\{\theta,N\}^\perp$.
		In the orthonormal basis $\theta,\frac{N+t\theta}{s}$ of $\operatorname{span}\{\theta,N\}$,
		using $a-s^2h'=3t_+$, we obtain the block
		\[
		\begin{pmatrix}0&-c\\-c&3t_+\end{pmatrix},
		\qquad c=\frac{s}{2}(a'-th').
		\]
		It suffices to bound the sum of the two smallest eigenvalues of
		the symmetric part. Indeed, for its eigenvalues
		$\lambda_1\le\cdots\le\lambda_n$ and orthonormal eigenvectors $v_i$,
		writing $\Pi_S$ for the orthogonal projection onto $S$, we have
		\[
		|z|\tr_S DG=\sum_{i=1}^n\lambda_i|\Pi_Sv_i|^2
		\ge\lambda_1+\lambda_2,\qquad
		0\le|\Pi_Sv_i|^2\le1,\quad\sum_{i=1}^n|\Pi_Sv_i|^2=2 .
		\]
		
		\smallskip
		\proofstep{2}{The eigenvalue bound}
		For $0\le t<1$, we have $c=\frac{s(2+t)}{2(1+t)}$ and $a=1+2t$.
		Since $a\ge3t$ and
		\[
		a(a-3t)-c^2=\frac{(1-t)t(8+7t)}{4(1+t)}\ge0 ,
		\]
		subtracting the block from $a\Id_2$ yields a positive semidefinite matrix.
		Thus both eigenvalues of the block are at most $a$, and
		$\lambda_1+\lambda_2=3t$.
		For $-1<t<0$, the eigenvalues of the block are $\pm c$, with
		\[
		0\le c=\frac{s(2-t)}{2(1-t)^2}\le1,\qquad
		a=\frac{1+t}{1-t}\ge1+2t .
		\]
		Consequently $\lambda_1+\lambda_2\ge\min\{0,a-c\}\ge2t\ge3t$.
		By continuity, the estimate holds also at $t=\pm1$.
	\end{proof}
	
	The planar calculation above suggests the bound $3\sqrt{s^2+t_+^2}$.
	In \Sec{sec:matrix} we prove that it holds for every admissible $B$,
	including those with a component perpendicular to the chord plane.
	
	\begin{lemma}\label{lem:matrix}
		For $|N|=1$, $B\perp N$, $|B|\le1$ and $z\ne0$, the fields
		in~\eqref{eq:fields} satisfy
		\begin{equation}\label{eq:matrix}
			\normn{[G(z),V(z)]}\le3\sqrt{s^2+t_+^2}\le3 .
		\end{equation}
		The norm equals $3$ if and only if $|B|=1$, $t\ge0$ and
		$\theta\in\operatorname{span}\{N,B\}$.
	\end{lemma}
	
	\subsection{Integration of the two columns}
	We write $G_p,V_p,\phi_p$ for the fields and potential
	in~\eqref{eq:fields} with $N=N(p)$ and $B=B(p)$.
	All derivatives of these functions are taken in the ambient variable
	before evaluation at $X(x)-X(p)$.
	
	\begin{proposition}\label{prop:upper}
		The integrals in~\eqref{eq:JE} satisfy $J+E\le M^2$. If equality
		holds and $M>0$, then $|B|=1$ almost everywhere with respect to
		$\lambda$ and, for $\lambda$-almost every $p$,
		\begin{equation}\label{eq:affine}
			X(x)\in X(p)+\operatorname{span}\{N(p),B(p)\}
			\qquad\text{for $\lambda$-almost every }x.
		\end{equation}
	\end{proposition}
	
	\begin{proof}
		\proofstep{1}{A cutoff at the singularity}
		Fix $p$ where $N,B$ are defined. To apply~\eqref{eq:fv}
		and~\eqref{eq:closed} at the singularity, we use a smooth cutoff
		$\chi_\delta(z)=\chi\!\left(\frac{|z|}{\delta}\right)$, where $\chi$ is zero on $[0,1]$
		and one on $[2,\infty)$. The products $\chi_\delta G_p$ and
		$\chi_\delta\phi_p$ extend by zero to $C^1$ functions. Since
		\[
		|\nabla\chi_\delta|\le
		\frac{\|\chi'\|_\infty}{\delta}\mathbf 1_{\{\delta\le |z|\le2\delta\}},
		\qquad |DG_p|\le \frac{C}{|z|},\quad |\phi_p|\le C|z|,\quad|\nabla\phi_p|\le C ,
		\]
		by the product rule we have, uniformly in $p$ and $\delta$,
		\[
		|D(\chi_\delta G_p)|\le \frac{C}{|z|},\qquad
		|\chi_\delta G_p|+|\nabla(\chi_\delta\phi_p)|\le C .
		\]
		At $X(x)-X(p)$ the first bound becomes $\frac{C}{r(x,p)}$, which is
		integrable in $x$ with respect to $\mu$ by \Sec{sec:setup}.
		We use the second bound against $\dl(x)$.
		
		\smallskip
		\proofstep{2}{Integration of the two fields}
		We apply~\eqref{eq:fv} to $q\mapsto(\chi_\delta G_p)(q-X(p))$.
		Letting $\delta\to0$ by dominated convergence and applying
		Lemma~\ref{lem:trace} with $S=T_x$, we obtain
		\begin{align*}
			\int_\Sigma N(x)\cdot G_p(X(x)-X(p))\dl(x)
			&=\int_\Sigma \tr_{T_x}DG_p(X(x)-X(p))\dmu(x)\\
			&\ge 3\int_\Sigma\frac{-N(p)\cdot e(x,p)}{r(x,p)}\dmu(x).
		\end{align*}
		Integrating over $p\in\Sigma$ with respect to $\dl(p)$, we conclude that
		\begin{equation}\label{eq:Gint}
			3J\le\iint_{\Sigma\times\Sigma} N(x)\cdot G_p(X(x)-X(p))\dl(x)\dl(p) .
		\end{equation}
		Applying~\eqref{eq:closed} to $q\mapsto(\chi_\delta\phi_p)(q-X(p))$
		and passing to the limit as above, we obtain
		\[
		\int_\Sigma B(x)\cdot\nabla\phi_p(X(x)-X(p))\dl(x)=0 .
		\]
		By~\eqref{eq:fields}, we have
		\[
		V_p(X(x)-X(p))=3\big(e(x,p)\cdot B(p)\big)e(x,p)-\nabla\phi_p(X(x)-X(p)).
		\]
		Pairing this identity with $B(x)$ and integrating in $x,p$ against
		$\dl(x)\dl(p)$, we obtain
		\begin{equation}\label{eq:Vint}
			3E=\iint_{\Sigma\times\Sigma} B(x)\cdot V_p(X(x)-X(p))\dl(x)\dl(p) .
		\end{equation}
		
		\smallskip
		\proofstep{3}{The joint bound and equality}
		By~\eqref{eq:frame}, the columns $N(x),B(x)$ are orthogonal and
		$\|[N(x),B(x)]\|_{\op}=1$. Applying matrix duality and
		Lemma~\ref{lem:matrix}, we obtain
		\begin{align*}
			3(J+E)
			&\le \iint_{\Sigma\times\Sigma}\big[N(x)\cdot G_p(X(x)-X(p))+B(x)\cdot V_p(X(x)-X(p))\big]\dl(x)\dl(p)\\
			&\le \iint_{\Sigma\times\Sigma}\normn{[G_p(X(x)-X(p)),V_p(X(x)-X(p))]}\dl(x)\dl(p)
			\le 3M^2 .
		\end{align*}
		If $J+E=M^2$, the norm in the last integral equals $3$ for
		$\lambda\otimes\lambda$-almost every pair. By Fubini's theorem and
		the equality case of Lemma~\ref{lem:matrix}, we obtain~\eqref{eq:affine}
		and the assertion about $|B|$.
	\end{proof}
	
	\section{The matrix estimate}\label{sec:matrix}
	
	\begin{proof}[Proof of Lemma~\ref{lem:matrix}]
		Fix $N$ and the unit vector $\theta=\frac{z}{|z|}$.
		Recall that $t=-\theta\cdot N$ and $s=\sqrt{1-t^2}$.
		By~\eqref{eq:fields}, $G$ is independent of $B$ and $V$ is linear
		in $B$. For $|t|<1$, we show that the norm is largest when $B$ is a
		unit vector in $\operatorname{span}\{\theta,N\}$ perpendicular to $N$. We treat $t=\pm1$ at the end.
		
		\smallskip
		\proofstep{1}{The planar columns}
		Suppose $|t|<1$. The unit vector in the direction of the projection
		of $\theta$ onto $N^\perp$ is
		\[
		u=\frac{\theta+tN}{s}.
		\]
		Let $W$ be the second column in~\eqref{eq:fields} for $B=u$.
		In the same orthonormal basis $\theta,\frac{N+t\theta}{s}$ as in Lemma~\ref{lem:trace},
		the coordinates of $N$ and $u$ are $(-t,s)$ and $(s,t)$.
		Substituting these coordinates and $s^2h'=a-3t_+$ into~\eqref{eq:fields},
		we obtain
		\begin{equation}\label{eq:planar}
			[G,W]=\begin{pmatrix}a-th&s(3-h)\\ sh&a-th-3t_+\end{pmatrix},
			\qquad q=-\det[G,W].
		\end{equation}
		For $t\ge0$, the matrix in the reflected frame $(-R_\theta N,R_\theta u)$ is
		symmetric of trace three, as one sees by multiplying~\eqref{eq:planar}
		on the left by $\left(\begin{smallmatrix}t&s\\s&-t\end{smallmatrix}\right)$.
		For either sign of $t$, taking the difference of the diagonal
		entries and the sum of the off-diagonal entries, we find
		\[
		|G|^2+|W|^2+2q=(3t_+)^2+(3s)^2 .
		\]
		
		\smallskip
		\proofstep{2}{Comparison with an arbitrary second column}
		The squared singular values of $[G,V]$ are the eigenvalues of
		$[G,V]^{\trans}[G,V]$. Its trace is $|G|^2+|V|^2$ and its determinant
		is the squared area $|G\wedge V|^2=|G|^2|V|^2-(G\cdot V)^2$.
		We will use the two scalar inequalities
		\begin{equation}\label{eq:remainder}
			q>0,\qquad q\big(|W|^2+q\big)>h^2\big(|G|^2+q\big).
		\end{equation}
		Assuming~\eqref{eq:remainder} for now and using
		$2|G\wedge V|\le q+\frac{|G\wedge V|^2}{q}$, we obtain
		\begin{align*}
			\normn{[G,V]}^2
			&=|G|^2+|V|^2+2|G\wedge V|\\
			&\le |G|^2+q+\frac{q|V|^2+|G\wedge V|^2}{q}.
		\end{align*}
		To estimate the numerator, we split $B$ into its component along $u$
		and its component perpendicular to the plane. By~\eqref{eq:fields}, we have
		\[
		V=(B\cdot u)W-h\big(B-(B\cdot u)u\big).
		\]
		The second term is perpendicular to both $G$ and $W$.
		Using $|G\wedge W|^2=q^2$ and~\eqref{eq:remainder}, we obtain
		\begin{align*}
			q|V|^2+|G\wedge V|^2
			&=(B\cdot u)^2 q\big(|W|^2+q\big)\\
			&\quad+\big(|B|^2-(B\cdot u)^2\big)h^2\big(|G|^2+q\big)\\
			&\le |B|^2 q\big(|W|^2+q\big)\le q\big(|W|^2+q\big).
		\end{align*}
		Substituting this bound, we conclude that
		\[
		\normn{[G,V]}^2\le |G|^2+|W|^2+2q=9(s^2+t_+^2).
		\]
		By strictness in~\eqref{eq:remainder}, equality requires
		$|B|^2=(B\cdot u)^2=1$, that is, $B=\pm u$.
		Conversely, for $B=\pm u$ we have $V=\pm W$ and $|G\wedge V|=q$,
		so equality holds throughout.
		
		\smallskip
		\proofstep{3}{Verification of~\eqref{eq:remainder}}
		For $-1<t<0$, substituting $a=2h$ and $s^2=2(1-t)^2h$
		into~\eqref{eq:planar}, we obtain
		\[
		q=(1-8t+6t^2)h^2>h^2>0,\qquad
		|W|^2-|G|^2=3s^2(3-2h)>0 .
		\]
		These two bounds prove~\eqref{eq:remainder}.
		
		For $0\le t<1$, we have $a=1+2t$ and
		$\frac{1}{2}\le h=\frac{1}{2}+\log(1+t)<\frac{6}{5}$ since $\log 2<\frac{7}{10}$.
		By~\eqref{eq:planar}, we have
		\begin{align*}
			q&=1+t+(1+2t-2t^2)(h-1)-(h-1)^2,\\
			|G|^2+q&=3\big(1+t+(1-2t^2)(h-1)\big).
		\end{align*}
		For fixed $t$, the expression for $q$ is increasing in $h$ on
		$\left[\frac{1}{2},\frac{6}{5}\right]$, since its derivative is at least $1-\frac{2}{5}>0$.
		Evaluating at $h=\frac{1}{2}$, we obtain $q\ge\frac{1}{4}+t^2$.
		
		Using $|G|^2+|W|^2+2q=9$, we can write the difference in the
		second inequality of~\eqref{eq:remainder} as
		$9q-(q+h^2)(|G|^2+q)$. Expanding the product, we obtain
		\begin{equation}\label{eq:concave}
			\frac{9q-(q+h^2)(|G|^2+q)}{3(1-t)}
			=1+t-2(1+t+2t^2)(h-1)-(6+8t-4t^3)(h-1)^2 .
		\end{equation}
		The right side is concave in $h$. At $h=\frac{1}{2}$ and $h=\frac{6}{5}$, respectively,
		its values are
		\[
		\frac{1}{2}+2t^2+t^3,\qquad \frac{(1-t)(9-2t)(2t+1)}{25}.
		\]
		Both are positive for $0\le t<1$, proving~\eqref{eq:remainder}.
		
		\smallskip
		\proofstep{4}{Equality and endpoints}
		For $|t|<1$, the condition $B=\pm u$ is equivalent to $|B|=1$
		and $\theta\in\operatorname{span}\{N,B\}$. Under this condition the norm
		equals $3$ precisely when $s^2+t_+^2=1$, that is, when $t\ge0$.
		At $t=1$, we have $\theta=-N$, so $G=(h-3)N$ and $V=-hB$.
		By orthogonality, $\normn{[G,V]}=3-h+h|B|$.
		At $t=-1$, both columns vanish.
	\end{proof}
	
	\section{Equality and rigidity}\label{sec:rigid}
	
	\begin{proof}[Proof of Theorems~\ref{thm:min} and~\ref{thm:main}]
		Combining~\eqref{eq:lower} with Proposition~\ref{prop:upper}, we obtain
		$4\pi A\le J+E\le M^2$. This proves~\eqref{eq:main} and, when
		$\HH=0$, also~\eqref{eq:iso}. It remains to prove rigidity.
		
		\smallskip
		\proofstep{1}{Reduction to a plane}
		Suppose that $4\pi A=M^2$. Since $M>0$, by Proposition~\ref{prop:upper}
		we have $|B|=1$ $\lambda$-almost everywhere. By~\eqref{eq:frame}, $B=0$
		in the interior $\lambda$-almost everywhere. Hence
		$\int_\Sigma|\HH|\dmu=0$ and, by continuity, $\HH\equiv0$.
		Every component of $\Sigma$ has nonempty boundary, since on a closed
		component all the harmonic coordinates of $X$ would be constant.
		
		Now $\dd\lambda=\ds_\Ga$. Choose $p\in\Ga$ for which~\eqref{eq:affine}
		holds. Since $\operatorname{span}\{\nu(p),\tau(p)\}=T_p$ and every
		nonempty open boundary arc has positive length, by continuity we have
		\[
		X(\Ga)\subset X(p)+T_p .
		\]
		The projection $\Pi_p$ is fixed. Thus the normal component of $X-X(p)$
		relative to $T_p$ satisfies
		\[
		\Delta_\Sigma\big[(\Id_n-\Pi_p)(X-X(p))\big]=(\Id_n-\Pi_p)\HH=0,
		\qquad (\Id_n-\Pi_p)(X-X(p))|_\Ga=0 .
		\]
		Applying the maximum principle componentwise, we obtain
		$X(\Sigma)\subset X(p)+T_p$.
		
		\smallskip
		\proofstep{2}{The boundary is a single circle}
		Only $A$ and $L$ enter the rest of the proof, so we may change
		the boundary orientations. We orient $\Sigma$ by pulling back the
		orientation of the plane and use the induced orientations on $\Ga$. Writing $X=(X_1,X_2)$ in oriented orthonormal
		coordinates and applying Stokes' theorem, we obtain
		\[
		A=\int_\Sigma\mathrm dX_1\wedge\mathrm dX_2
		=\frac{1}{2}\int_\Ga(X_1\dd X_2-X_2\dd X_1)=\sum_j A_j ,
		\]
		where $A_j$ is the signed area of the $j$th boundary curve of length
		$L_j$. Translating its unit speed parametrization $\gamma_j$ to have
		mean zero preserves $A_j$. By Cauchy--Schwarz and Wirtinger's
		inequality on $[0,L_j]$, we have
		\[
		2|A_j|=\left|\int_0^{L_j}\det(\gamma_j,\gamma_j')\ds\right|
		\le\|\gamma_j\|_2\|\gamma_j'\|_2
		\le\frac{L_j}{2\pi}\|\gamma_j'\|_2^2=\frac{L_j^2}{2\pi}.
		\]
		Consequently $4\pi A\le\sum_j L_j^2\le L^2$. Equality requires a
		single boundary component of positive signed area. Let $\gamma$ be
		its centered parametrization and $R$ the positive rotation through
		$\frac{\pi}{2}$ in the oriented plane. By the equality cases of Cauchy--Schwarz
		and Wirtinger's inequality, respectively, we have
		\[
		\gamma'=\frac{\|\gamma'\|_2}{\|\gamma\|_2}\,R\gamma,
		\qquad \frac{\|\gamma'\|_2}{\|\gamma\|_2}=\frac{2\pi}{L}.
		\]
		Thus $\gamma$ traverses a circle once in the positive direction.
		
		\smallskip
		\proofstep{3}{Exclusion of multiple sheets}
		Translating $X$ by the same vector used to center the boundary
		curve, we have $X|_\Ga=\gamma$ in arclength coordinates.
		The interior map is an orientation-preserving local diffeomorphism.
		Denoting by $D$ the open disk bounded by $\gamma$ and applying
		Lemma~\ref{lem:degree}, we obtain
		\[
		\#X^{-1}(y)=\operatorname{wind}(\gamma,y)=\mathbf 1_D(y)
		\qquad (y\in\R^2\setminus\partial D).
		\]
		No interior point can map to the circle, since its image neighborhood
		would meet the exterior. Thus $X$ embeds $\Sigma$ as the closed
		round disk. Conversely, every such disk attains equality.
	\end{proof}
	
	\section{Proof of the Sobolev inequalities}\label{sec:weighted}
	
	\begin{proof}[Proof of Theorem~\ref{thm:sob}]
		\proofstep{1}{The level set argument}
		Almost every $a>0$ is a regular value of both
		$f$ and its restriction to $\Ga$. The closure of
		$\Omega_a=\{f>a\}$ then has piecewise smooth boundary with
		finitely many transverse corners. At each corner, $f-a$ and a
		boundary defining function are local coordinates. Rounding the
		resulting quadrant at scale $\delta$ changes boundary length by
		$O(\delta)$ and both area and the integral of $|\HH|$ by
		$O(\delta^2)$. Applying Theorem~\ref{thm:main} and passing to the
		limit as $\delta\to0$, we obtain
		\[
		2\sqrt{\pi}\,\mu(\Omega_a)^{\frac{1}{2}}\le
		\length(\{f=a\}\cap\operatorname{int}\Sigma)
		+\length(\Ga\cap\Omega_a)+\int_{\Omega_a}|\HH|\dmu .
		\]
		This bound also holds if
		$\Omega_a$ is empty. By the coarea formula and Fubini's theorem, we have
		\begin{align*}
			\int_0^\infty\length(\{f=a\}\cap\operatorname{int}\Sigma)\dd a
			&=\int_\Sigma|\nabla_\Sigma f|\dmu,\\
			\int_0^\infty\length(\Ga\cap\Omega_a)\dd a&=\int_\Ga f\ds,\\
			\int_0^\infty\int_{\Omega_a}|\HH|\dmu\dd a&=\int_\Sigma f|\HH|\dmu .
		\end{align*}
		Integrating the level set estimate, we deduce~\eqref{eq:weak}
		from the integral triangle inequality in $L^2(\Sigma)$,
		\begin{equation}\label{eq:layer}
			\|f\|_2=\left\|\int_0^\infty \mathbf{1}_{\Omega_a}\dd a\right\|_2
			\le \int_0^\infty \mu(\Omega_a)^{\frac{1}{2}}\dd a .
		\end{equation}
		
		\smallskip
		\proofstep{2}{Weighted first variation and Stokes' theorem}
		For the stronger estimate, we assume that $\Sigma$ is orientable and
		fix an orientation. Let $R$ be the positive rotation through $\frac{\pi}{2}$
		in each tangent plane. We use the induced boundary orientation,
		so $\tau=R\nu$ on $\Ga$.
		The measure
		\[
		\dd\lambda_f=f\ds_\Ga+|\nabla_\Sigma f+f\HH|\dmu
		\]
		has total mass equal to the right side of~\eqref{eq:strong}, since
		$\nabla_\Sigma f\perp\HH$. As in~\eqref{eq:frame}, we define the
		unit field $N_f$ $\lambda_f$-almost everywhere by
		\begin{equation}\label{eq:weightedN}
			N_f\dd\lambda_f=f\nu\ds_\Ga-(\nabla_\Sigma f+f\HH)\dmu .
		\end{equation}
		We rotate its tangential component to define
		$B_f(x)=R\Pi_xN_f(x)$. Then $N_f\perp B_f$ and $|B_f|\le1$.
		Applying $R\Pi_x$ to~\eqref{eq:weightedN} and using $\Pi_x\HH(x)=0$,
		we obtain
		\begin{equation}\label{eq:weightedB}
			B_f\dd\lambda_f=f\tau\ds_\Ga-R\nabla_\Sigma f\dmu .
		\end{equation}
		
		Applying the divergence theorem to the tangential part of
		$f(Z\circ X)$ and using~\eqref{eq:weightedN}, we obtain
		\begin{equation}\label{eq:wfv}
			\begin{aligned}
				\int_\Sigma f(x)\tr_{T_x}DZ(X(x))\dmu(x)
				&=\int_\Ga f(Z\circ X)\cdot\nu\ds
				-\int_\Sigma (Z\circ X)\cdot(\nabla_\Sigma f+f\HH)\dmu\\
				&=\int_\Sigma Z(X(x))\cdot N_f(x)\dd\lambda_f(x).
			\end{aligned}
		\end{equation}
		For a smooth ambient one-form $\eta$ and a positively oriented
		orthonormal basis $v_1,v_2$ of $T_x$, we have
		\[
		(\mathrm df\wedge X^*\eta)_x(v_1,v_2)
		=v_1(f)\,\eta_{X(x)}(v_2)-v_2(f)\,\eta_{X(x)}(v_1)
		=\eta_{X(x)}(R\nabla_\Sigma f(x)).
		\]
		By~\eqref{eq:weightedB} and Stokes' theorem, we have
		\begin{equation}\label{eq:wstokes}
			\begin{aligned}
				\int_\Sigma\eta_{X(x)}(B_f(x))\dd\lambda_f(x)
				&=\int_\Ga f\eta(\tau)\ds-\int_\Sigma\mathrm df\wedge X^*\eta\\
				&=\int_\Sigma f\,\mathrm d(X^*\eta).
			\end{aligned}
		\end{equation}
		In particular the left side vanishes for exact forms.
		By approximation this holds for $\eta=\mathrm d\phi$ with $\phi\in C^1$.
		
		The weighted analogues of~\eqref{eq:JE} are
		\[
		\begin{aligned}
			J_f&=\iint_{\Sigma\times\Sigma}\frac{-N_f(p)\cdot e(x,p)}{r(x,p)}
			f(x)\dmu(x)\dd\lambda_f(p),\\
			E_f&=\iint_{\Sigma\times\Sigma}
			\big(B_f(x)\cdot e(x,p)\big)\big(B_f(p)\cdot e(x,p)\big)\dd\lambda_f(x)\dd\lambda_f(p).
		\end{aligned}
		\]
		Since $f$ and $|\nabla_\Sigma f+f\HH|$ are bounded, the growth estimates
		\eqref{eq:growth} hold for $f\dmu$ and $\lambda_f$ with a constant
		depending on $X$ and $f$. Repeating the proof of
		Proposition~\ref{prop:upper} with~\eqref{eq:wfv} and the exact-form
		case of~\eqref{eq:wstokes} in place of~\eqref{eq:fv}
		and~\eqref{eq:closed}, we obtain
		\begin{equation}\label{eq:wupper}
			J_f+E_f\le\lambda_f(\Sigma)^2 ,
		\end{equation}
		with equality at positive mass only if $|B_f|=1$
		$\lambda_f$-almost everywhere.
		
		\smallskip
		\proofstep{3}{A nonnegative kernel}
		We combine the two integrals before taking the limit.
		For a positively oriented orthonormal basis $u,v$ of $T_x$, let
		$K_x=uv^{\trans}-vu^{\trans}$. This matrix is independent of the
		chosen positive basis and satisfies $K_xK_x^{\trans}=\Pi_x$.
		
		For $\varepsilon>0$, we define $J_{f,\varepsilon}$ and $E_{f,\varepsilon}$
		by multiplying the integrands of $J_f$ and $E_f$ by
		$\frac{r(x,p)^2}{r(x,p)^2+\varepsilon^2}$. With
		$\Phi_\varepsilon(z)=\frac{1}{2}\log(|z|^2+\varepsilon^2)$, we obtain
		\begin{align*}
			J_{f,\varepsilon}
			&=\frac{1}{2}\iint_{\Sigma\times\Sigma}
			D^2\Phi_\varepsilon(X(x)-X(p)):(\Pi_x+\Pi_p)
			f(x)f(p)\dmu(x)\dmu(p),\\
			E_{f,\varepsilon}
			&=\iint_{\Sigma\times\Sigma}
			D^2\Phi_\varepsilon(X(x)-X(p)):(K_xK_p^{\trans})
			f(x)f(p)\dmu(x)\dmu(p).
		\end{align*}
		For the first identity we apply~\eqref{eq:wfv} in $p$ and symmetrize
		as in~\eqref{eq:potential}. For the second we apply~\eqref{eq:wstokes}
		in $x$ to the differential of
		$q\mapsto\Phi_\varepsilon(q-X(p))\,B_f(p)\cdot(q-X(p))$. By the product rule,
		we have
		\[
		E_{f,\varepsilon}=-\iint_{\Sigma\times\Sigma}
		\Phi_\varepsilon(X(x)-X(p))\,B_f(x)\cdot B_f(p)
		\dd\lambda_f(x)\dd\lambda_f(p).
		\]
		We then apply~\eqref{eq:wstokes} in each variable as in~\eqref{eq:stokes2},
		using the oriented surface itself in place of the cone.
		
		By symmetry of the Hessian, the sum is
		\begin{equation}\label{eq:wkernel}
			J_{f,\varepsilon}+E_{f,\varepsilon}
			=\iint_{\Sigma\times\Sigma} Q_\varepsilon(x,p)
			f(x)f(p)\dmu(x)\dmu(p),
		\end{equation}
		where, for $S=K_x+K_p$, $z=X(x)-X(p)$ and $\rho^2=|z|^2+\varepsilon^2$,
		\[
		Q_\varepsilon(x,p)=\frac{1}{2} D^2\Phi_\varepsilon(z):(SS^{\trans})
		=\frac{|S|_{\mathrm F}^2}{2\rho^2}-\frac{|S^{\trans}z|^2}{\rho^4}
		\ge\frac{\varepsilon^2|S|_{\mathrm F}^2}{2\rho^4}\ge0 .
		\]
		Indeed, in an orthonormal basis with $z=|z|e_1$, skew-symmetry implies
		\[
		|S^{\trans}z|^2=|z|^2\sum_{j>1}S_{1j}^2
		\le |z|^2\sum_{i<j}S_{ij}^2=\frac{1}{2}|z|^2|S|_{\mathrm F}^2,
		\]
		where $|S|_{\mathrm F}^2=S:S$ is the squared Frobenius norm.
		
		\smallskip
		\proofstep{4}{The contribution of the diagonal}
		Since $Q_\varepsilon$ and $f$ are nonnegative, it suffices to keep
		one local sheet even at a self-intersection. Fix an interior point
		$p$ and $b>0$. For $\varepsilon$ sufficiently small depending on $p,b$,
		we use geodesic normal coordinates $x=\exp_p(\varepsilon v)$.
		Uniformly for $v\in T_p\Sigma$ with $|v|<b$, as $\varepsilon\to0$ we have
		\[
		r(x,p)\le\varepsilon|v|,\qquad
		\dmu(x)=\varepsilon^2(1+o(1))\dd v,\qquad
		|K_x+K_p|_{\mathrm F}^2\longrightarrow4\tr\Pi_p=8 .
		\]
		Thus
		\[
		\liminf_{\varepsilon\to0}\int_\Sigma Q_\varepsilon(x,p)f(x)\dmu(x)
		\ge 4f(p)\int_{|v|<b}\frac{\dd v}{(1+|v|^2)^2}
		=4\pi f(p)\frac{b^2}{1+b^2}.
		\]
		We let $b\to\infty$ for each interior $p$. Since $\mu(\Ga)=0$,
		we can now apply Fatou's lemma
		with respect to $f(p)\dmu(p)$ in~\eqref{eq:wkernel}. Together with~\eqref{eq:wupper},
		we obtain
		\[
		4\pi\int_\Sigma f^2\dmu
		\le\liminf_{\varepsilon\to0}(J_{f,\varepsilon}+E_{f,\varepsilon})
		=J_f+E_f\le\lambda_f(\Sigma)^2 .
		\]
		The equality follows by dominated convergence in the original
		regularized integrals, using $\frac{\|f\|_\infty}{r(x,p)}$ and $1$ as
		majorants. This proves~\eqref{eq:strong}.
		
		\smallskip
		\proofstep{5}{Equality}
		Assume $f\not\equiv0$. Equality in~\eqref{eq:strong} implies equality
		in~\eqref{eq:wupper}, so $|\Pi_x N_f(x)|=|B_f(x)|=1$ $\lambda_f$-almost
		everywhere. Thus the unit vector $N_f(x)$ is tangent there.
		Taking normal parts in~\eqref{eq:weightedN}, we obtain
		\[
		0=(\Id_n-\Pi_x)N_f(x)\dd\lambda_f(x)=-f(x)\HH(x)\dmu(x) .
		\]
		By continuity, $f\HH=0$, so the right sides of~\eqref{eq:weak}
		and~\eqref{eq:strong} coincide.
		
		\begin{samepage}
			Now suppose equality holds in~\eqref{eq:weak}. Then we have equality
			in~\eqref{eq:layer}. Pairing the layer representation with $\frac{f}{\|f\|_2}$,
			we obtain
			\[
			0=\int_0^\infty
			\left(\mu(\Omega_a)^{\frac{1}{2}}-\frac{1}{\|f\|_2}\int_{\Omega_a}f\dmu\right)\dd a .
			\]
			The integrand is nonnegative by Cauchy--Schwarz. Hence $f$ and
			$\mathbf 1_{\Omega_a}$ attain equality in Cauchy--Schwarz for almost
			every $0<a<\max f$. Fixing one such $a$, we have
			$f=c\mathbf 1_{\Omega_a}$ almost everywhere for some $c>0$.
			By continuity, $f(\Sigma)\subset\{0,c\}$, so the positive set of $f$
			is a union of connected components. Applying Theorem~\ref{thm:main} to this union,
			we conclude that it is one embedded round planar disk. The converse
			follows by direct substitution.
		\end{samepage}
	\end{proof}
	
	\noindent\emph{Remark (Weighted projection counts).}
	With the orientation of $\Sigma$ fixed, we can also estimate
	\eqref{eq:wkernel} by Gaussian projection.
	As in \Sec{sec:lower}, let $Y=PX$. Write $d_x=\det\nolimits_P K_x$, so $|d_x|=D_x(P)$. Applying~\eqref{eq:Gaussian}
	with both matrices equal to $K_x+K_p$, we obtain
	\[
	Q_\varepsilon(x,p)=\pi\,\E\!\left[
	\gamma_\varepsilon(Y(x)-Y(p))(d_x+d_p)^2\right].
	\]
	For each regular value $y\notin Y(\Ga)$ and $\sigma=\pm1$, set
	$m_\sigma(y)=\sum_{x\in Y^{-1}(y),\,\sigma d_x>0}f(x)$.
	Their sum $m_++m_-$ counts all sheets with weight $f$,
	while $m_+-m_-$ counts them with signs.
	By the identity
	\[
	(d_x+d_p)^2=(|d_x|-|d_p|)^2+4|d_xd_p|\,\mathbf 1_{\{d_xd_p>0\}},
	\]
	we may drop the first term and retain only pairs with $d_xd_p>0$.
	Applying the area formula to each sign as in~\eqref{eq:gap}, we obtain
	\[
	J_{f,\varepsilon}+E_{f,\varepsilon}\ge
	4\pi\,\E\sum_{\sigma=\pm1}
	\|\gamma_{\frac{\varepsilon}{\sqrt{2}}}*m_\sigma\|_{L^2(\R^2)}^2 .
	\]
	Since $0\le m_\sigma\le\|f\|_\infty m_P$, we may apply~\eqref{eq:limit}.
	Since $m_+(y)^2+m_-(y)^2\ge\sum_{x\in Y^{-1}(y)}f(x)^2$ for almost
	every $y$, applying~\eqref{eq:first} with weight $f^2$ yields
	$J_f+E_f\ge4\pi\int_\Sigma f^2\dmu$.
	
	\section*{Use of artificial intelligence}
	OpenAI's Codex was used to develop the proof, including
	the Gaussian projection argument and the construction of the two
	vector fields, and to draft
	and revise the manuscript. The authors take full responsibility for
	the content of this article.

\end{document}